\documentclass[11pt,reqno]{amsart}
\usepackage[T1]{fontenc}
\usepackage{lmodern,amssymb}
\usepackage[a4paper,margin=30mm]{geometry}
\usepackage{enumitem,needspace}
\usepackage{xcolor}
\usepackage[colorlinks=true,linkcolor=blue!45!black,citecolor=blue!45!black,urlcolor=blue!45!black]{hyperref}

\newtheorem{theorem}{Theorem}[section]
\newtheorem{corollary}[theorem]{Corollary}
\newtheorem{proposition}[theorem]{Proposition}
\newtheorem{lemma}[theorem]{Lemma}
\newtheorem{conjecture}[theorem]{Conjecture}
\newtheorem{question}[theorem]{Question}
\theoremstyle{remark}
\newtheorem{remark}[theorem]{Remark}

\newcommand{\Q}{\mathbf Q}
\newcommand{\Z}{\mathbf Z}
\newcommand{\F}{\mathbf F}
\newcommand{\C}{\mathbf C}
\newcommand{\FF}{\mathbb F}       
\newcommand{\Ag}{\mathcal A}
\newcommand{\Zhat}{\widehat{\Z}}
\newcommand{\Kbar}{\overline K}
\newcommand{\rhobar}{\bar\rho}
\DeclareMathOperator{\GL}{GL}
\DeclareMathOperator{\SL}{SL}
\DeclareMathOperator{\PGL}{PGL}
\DeclareMathOperator{\End}{End}
\DeclareMathOperator{\Hom}{Hom}
\DeclareMathOperator{\Gal}{Gal}
\DeclareMathOperator{\Aut}{Aut}
\DeclareMathOperator{\Pic}{Pic}
\DeclareMathOperator{\Nm}{N}
\DeclareMathOperator{\Spec}{Spec}

\title[Serre's uniformity question and the Bombieri--Lang conjecture]{On Serre's uniformity question and\\ the Bombieri--Lang conjecture}
\author{George C. Țurcaș}
\address{Babeș-Bolyai University, Cluj-Napoca, Romania}
\email{george.turcas@ubbcluj.ro}
\hypersetup{bookmarksdepth=2, pdftitle={On Serre's uniformity question and the Bombieri--Lang conjecture},
  pdfauthor={George C. Țurcaș}}
\date{December 2026}

\begin{document}
\begin{abstract}
Assuming the weak Bombieri--Lang conjecture, we show that for every $d\geq 1$ there is a constant $P(d)$ with the following property. If $K$ is a number field of degree at most $d$ and $E$ is an elliptic curve over $K$ without complex multiplication, then for every prime $p>P(d)$ the image of the mod $p$ Galois representation of $E$ contains $\SL_2(\F_p)$. In particular, under this conjecture, Serre's uniformity question has a positive answer over every number field, and the index of the image of the adelic Galois representation of $E$ is bounded in terms of $d$ alone. The proof is geometric. If the mod $p$ image of $E$ does not contain $\SL_2(\F_p)$, we construct principally polarised abelian surfaces isogenous to $E\times E$ which are pairwise non-isomorphic, even over an algebraic closure of $K$, and whose number grows with $p$. For each pair $(E,p)$, these surfaces give points on one fixed Siegel modular threefold, all defined over a common number field whose degree is bounded in terms of $d$. For large $p$ this contradicts a uniform bound for the number of such points, which follows from the conjecture by results of Brunebarbe and of Abramovich and Voloch.
\end{abstract}
\maketitle

\setcounter{tocdepth}{1}
\tableofcontents

\section{Introduction}

In 1972 Serre proved that, for an elliptic curve $E$ without complex multiplication over a number field $K$, the Galois image on $E[p]$ is
$\GL_2(\F_p)$ for all sufficiently large primes $p$. He asked whether one could choose a single bound for all such curves over $K$
\cite[\S4.3]{Ser}. We show that the weak Bombieri--Lang conjecture gives a positive answer. More precisely, once $p$ exceeds a bound depending only on $[K:\Q]$, the image contains $\SL_2(\F_p)$. The determinant
is then the only possible obstruction to surjectivity, and the image is all of $\GL_2(\F_p)$ whenever $p$ is unramified in $K$.

The results are stated in \S\ref{ss:results}. The idea of the proof, explained in \S\ref{ss:idea}, is to use a single exceptional prime $p$ to produce points on a fixed Siegel modular threefold. These points are all defined over one number field of bounded degree, yet their
number grows with $p$. After replacing $K$ by an extension of bounded degree, there are two cases. If $E$ admits an isogeny $E\to E'$ of degree $p$, we vary the principal polarisation on the surface $E\times E'$. If the Galois image on $E[p]$ is contained in a non-split Cartan subgroup, we glue two copies of $E$ along their $p$-torsion in many inequivalent ways.

\subsection{Serre's uniformity question}

Let $K$ be a number field, let $\Kbar$ be an algebraic closure of $K$ and write $G_K=\Gal(\Kbar/K)$. If $E$ is an elliptic curve defined over $K$ and $p$ is a prime, the action of $G_K$ on the group $E[p]$ of $p$-torsion points of $E$ gives rise to the mod $p$ Galois representation
\[
\rhobar_{E,p}\colon G_K\longrightarrow \Aut(E[p])\cong\GL_2(\F_p).
\]
We say that $E$ is \emph{non-CM} if it does not have complex multiplication over $\Kbar$, that is, if $\End_{\Kbar}(E)=\Z$. A celebrated theorem of Serre \cite[Th\'eor\`eme~2]{Ser} asserts that if $E$ is non-CM, then there is a constant $C(E,K)$ such that $\rhobar_{E,p}$ is surjective for every prime $p>C(E,K)$. In the same paper, Serre asked whether this constant can be chosen independently of the elliptic curve \cite[\S4.3]{Ser}.

\begin{question}[Serre's uniformity question]\label{q:serre}
Let $K$ be a number field. Is there a constant $C(K)$, depending only on $K$, such that $\rhobar_{E,p}$ is surjective for every non-CM elliptic curve $E$ over $K$ and every prime $p>C(K)$?
\end{question}

This question has been something of an obsession for the author ever since the second year of his PhD, when he was working on Fermat's equation over imaginary quadratic fields. To apply Serre's modularity conjecture to the Frey curve attached to a putative solution, he needed its mod $p$ representation to be absolutely irreducible. The trouble was that the curve depended on the solution and on the exponent $p$, so a bound depending on the curve was of little use. This is how uniformity became a hypothesis in \cite[Theorem~5.3]{Tur}. It also led to joint work with Filip Najman \cite{NT} on irreducibility under a condition on the reduction of the curve.

In this paper we deduce a positive answer to Question~\ref{q:serre} over every number field from the weak Bombieri--Lang conjecture (Conjecture~\ref{conj:BL}). Alp\"oge's recent announcement of a proof of this conjecture \cite{AlpPost} prompted the author to write up this argument (see \S\ref{ss:announcement}).

\smallskip
\noindent\emph{Over the rationals.}
In 1981 Serre asked whether one could take $C(\Q)=37$ \cite[\S8.4, Question~2]{Ser81}. This would be best possible, since some non-CM elliptic curves over $\Q$ admit a rational isogeny of degree $37$. More than fifty years after Serre first raised the uniformity question, one case remains open over $\Q$ (see, however, \S\ref{ss:announcement}).

Over $\Q$ the determinant of $\rhobar_{E,p}$ is surjective. For $p\geq5$, the classification of the subgroups of $\GL_2(\F_p)$ \cite[\S2]{Ser} therefore shows that, if $\rhobar_{E,p}$ is not surjective, then its image lies in a Borel subgroup or in the normaliser of a Cartan subgroup, or else its projective image is $A_4$, $S_4$ or $A_5$. Mazur's theorem on rational isogenies \cite{Maz78} rules out the Borel case for non-CM curves when $p>37$, and Serre \cite[\S8.4, Lemme~18]{Ser81} ruled out the exceptional projective images for $p>13$. Banwait and Cremona \cite[Corollary~1.9]{BC} showed that this bound is sharp by finding three rational $j$-invariants with projective mod $13$ image $S_4$.

The normaliser of a split Cartan subgroup resisted for much longer. Bilu and Parent \cite{BP} excluded it for all sufficiently large $p$. Bilu, Parent and Rebolledo \cite{BPR} then treated every $p\geq11$ except $13$, and Balakrishnan, Dogra, M\"uller, Tuitman and Vonk \cite{BDMTV} settled $p=13$. In the non-split case, Zywina \cite[Proposition~1.13]{ZywPoss} showed that if $p>37$ and $\rhobar_{E,p}$ is not surjective, then its image is the full normaliser or a particular subgroup of index three in it. Le Fourn and Lemos \cite{LFL} ruled out the latter for $p>1.4\cdot10^7$, and Furio and Lombardo \cite[Theorem~1.5]{FL} for every $p>37$. What remains, and it is a notoriously difficult problem, is to decide whether the full normaliser of a non-split Cartan subgroup can occur for arbitrarily large $p$.

\smallskip
\noindent\emph{Isogenies over number fields.}
Already the Borel case looks different over a number field $K$. An elliptic curve over $K$ admits a $K$-rational $p$-isogeny precisely when $G_K$ preserves a line in $E[p]$. If $K$ contains the Hilbert class field of an imaginary quadratic field, CM elliptic curves give examples for infinitely many primes $p$. For a fixed $K$, Momose \cite[Theorem~A]{Mom} distinguished three possible types of isogeny character when $p$ is sufficiently large. Over any fixed quadratic field other than an imaginary quadratic field of class number one, he proved unconditionally that the set of prime degrees is finite \cite[Theorem~B]{Mom}. Larson and Vaintrob \cite{LV} proved, under the generalised Riemann hypothesis (GRH), that only finitely many prime isogeny degrees occur over $K$ if $K$ contains no such Hilbert class field.

Barinder Banwait made Momose's quadratic result explicit. His algorithm uses GRH to bound the primes of the second type \cite{Ban}. For example, under GRH he showed that over $\Q(\sqrt{5})$ the list is Mazur's list over $\Q$ with just two additions, $23$ and $47$ \cite[Theorem~1.10]{Ban}. In joint work with Najman and Padurariu, Banwait also determined, under GRH, all cyclic isogeny degrees for each of nineteen quadratic fields \cite[Theorem~1.2]{BNP}. Banwait and Derickx \cite[Theorems~1.4 and~1.7--1.8]{BD} revisited Momose's argument for general number fields, treating in particular the difficulties that arise when $K/\Q$ is not Galois. Combining their algorithm with computations of cubic points on modular curves by Box, Gajovi\'c and Goodman \cite{BGG}, they obtained exact lists of prime degrees for three cubic fields under GRH.

What can one say if only $d=[K:\Q]$ is fixed? Merel's theorem \cite{MerelTorsion} bounds the order of $E(K)_{\rm tors}$ in terms of $d$. For isogenies a first difficulty is that a subgroup can be defined over $K$ even when none of its generators is. Banwait and Derickx \cite[Question~1.1(2)]{BDstrong} ask whether only finitely many prime isogeny degrees occur on non-CM curves over fields of degree $d$, and whether one can determine the list. They obtain unconditional bounds in terms of $d$ for several classes of isogeny characters. 

Local information about the curve can also give uniform bounds. Najman and the author \cite[Theorems~1.2 and~1.3]{NT} proved that if $K$ is quadratic and $E/K$ has multiplicative reduction at the prime above an inert rational prime $q>5$, then $\rhobar_{E,p}$ is irreducible over $\F_p$ for every $p>71$. For fields of degree $d>2$ the same holds for every $p>65(2d)^6$, provided that $E$ has multiplicative reduction above a totally inert prime $q>d-1$. These results exclude a $K$-rational $p$-isogeny. For other results under local hypotheses over quadratic fields, see Michaud-Jacobs \cite{MJ} and \cite{TurIsog}.

A different kind of bound allows dependence on the height of the curve. Masser and W\"ustholz \cite{MW} proved that the image contains $\SL_2(\F_p)$ whenever
\[
  p>c\,\max\{[K:\Q],h(j(E))\}^{\gamma},
\]
where $h$ is the absolute logarithmic Weil height and $c$, $\gamma$ are absolute constants. Lombardo \cite{Lom} gave an explicit adelic index bound in terms of $[K:\Q]$ and the Faltings height of $E$. Over $\Q$, Bisatt, Furio and Lombardo \cite[Theorem~1.2]{BFL} now bound that index by $C_\varepsilon\max\{1,h(j(E))\}^{2+\varepsilon}$ for every $\varepsilon>0$, with $C_\varepsilon$ effective. Over the function field of a curve of genus $g$ over a finite field, Cojocaru and Hall \cite[Theorem~1]{CH} proved that for every elliptic curve with non-constant $j$-invariant the geometric mod $\ell$ image is $\SL_2(\F_\ell)$ for all sufficiently large primes $\ell$ different from the characteristic.

\subsection{Applications of uniformity}\label{ss:applications}

A positive answer to Question~\ref{q:serre} is widely expected, and a number of results in the literature are conditional on it. We begin with the one which first brought the question to the author's attention. Let $K$ be an imaginary quadratic field of class number one. The hypotheses of \cite[Theorem~5.3]{Tur} are Serre's modularity conjecture over $K$, in the form of \cite[Conjecture~2.2]{Tur}, and a positive answer to Question~\ref{q:serre} for $K$. The conclusion is that, for all sufficiently large primes $p$, the equation $a^p+b^p+c^p=0$ has no solution in $K$ with $abc\neq0$, apart from the scalar multiples of the permutations of $(1,\omega,\omega^2)$ when $K=\Q(\sqrt{-3})$, where $\omega$ is a primitive cube root of unity. For the non-CM Frey curves, uniformity gives surjectivity for all sufficiently large $p$, hence the absolute irreducibility needed for modularity. 

There are other Diophantine problems in which the same question about Frey curves arises. Nowroozi and Siksek \cite[Theorem~4 and \S6]{NS} studied the elliptic divisibility sequence obtained from the denominators of the multiples of a rational point of infinite order on an elliptic curve over $\Q$. They proved that, if the point is not integral on the given integral Weierstrass model, then the sequence contains only finitely many perfect powers, assuming Serre's uniformity and modularity conjectures and the Ramanujan--Petersson conjecture over number fields.

Uniformity also has consequences for the geometry of modular curves. Bourdon, Ejder, Liu, Odumodu and Viray \cite[Corollary~1.7(a)]{BELOV} showed that a positive answer to Question~\ref{q:serre} over a fixed field $K$ would leave only finitely many elements of $K$ that occur as the $j$-invariant of an isolated point on some $X_1(n)$, even as $n$ varies. Over $\Q$, Zywina \cite[Theorem~1.4]{ZywIndices} gave an equivalent formulation of Serre's uniformity question in terms of the adelic image. It asks whether, apart from finitely many rational $j$-invariants, the index of this image for every non-CM elliptic curve over $\Q$ belongs to a certain explicit finite set.

\subsection{The Bombieri--Lang conjecture}

The Bombieri--Lang conjecture is a far-reaching generalisation of Mordell's conjecture to varieties of arbitrary dimension. Recall that a smooth projective variety $Y$ of dimension $n$ over a field of characteristic zero is said to be \emph{of general type} if its canonical bundle $\omega_Y$ is big, that is, if the dimension of $H^0(Y,\omega_Y^{\otimes r})$ grows like $r^n$ as $r\to\infty$. An arbitrary variety is of general type if it is birational to a smooth projective variety of general type. For example, a curve is of general type if and only if its genus is at least $2$.

\begin{conjecture}[Bombieri--Lang]\label{conj:BL}
Let $k$ be a number field and let $Y$ be a smooth, projective, geometrically integral variety of positive dimension over $k$. If $Y$ is of general type, then the set $Y(k)$ of $k$-rational points of $Y$ is not Zariski dense in $Y$.
\end{conjecture}

For the smooth projective varieties considered here, this is the non-density statement in Alp\"oge's announcement \cite{AlpStatements}. We return to the announcement in \S\ref{ss:announcement}.

For curves, this is Mordell's conjecture, which was proved by Faltings \cite{Fal83}. Faltings also proved the conjecture for subvarieties of abelian varieties \cite{Fal91,Fal94}. The question was raised by Bombieri for surfaces of general type, and the conjecture was formulated in general by Lang \cite{Lang} as part of a more precise set of conjectures. Hindry and Silverman discuss their history in \cite[\S F.5.2]{HS}. The statement above is sometimes called the \emph{weak} Bombieri--Lang conjecture, in order to distinguish it from a stronger form which predicts the existence of a proper closed subset $Z\subsetneq Y$ such that $(Y\setminus Z)(L)$ is finite for every finite extension $L/k$. We use the weak form in arbitrary dimension, even though we shall count points on a threefold (see Remark~\ref{rem:lang}).

A remarkable feature of Conjecture~\ref{conj:BL}, discovered by Caporaso, Harris and Mazur \cite{CHM}, is that this purely qualitative statement about one variety at a time implies uniform bounds in families. They showed that, under the conjecture, the number of rational points on a smooth projective curve of genus $g\geq2$ over a number field $k$ is bounded in terms of $g$ and $k$. Pacelli \cite{Pac} proved that this bound can be chosen to depend only on $g$ and on the degree $[k:\Q]$, and Abramovich and Voloch \cite{AV} extended these results to families of higher-dimensional varieties whose positive-dimensional geometric subvarieties are all of general type. Their theorem depended on the fibred power conjecture of \cite{CHM}, which was subsequently proved by Abramovich \cite{Abr}. Our proof is an application of the theorem of Abramovich and Voloch to a particular Siegel modular variety, in the spirit of the work of Abramovich and V\'arilly-Alvarado \cite{AVALang} on level structures on abelian varieties.

\subsection{A recent announcement}\label{ss:announcement}

On 7 December 2026 Alp\"oge announced \cite{AlpPost} that he and a colleague have obtained proofs of several central conjectures in Diophantine geometry, among them Vojta's conjecture and, with it, the Bombieri--Lang conjecture. The accompanying archive gives the statements in Lean and omits their proofs \cite{AlpStatements}. There the Bombieri--Lang conjecture is stated for an integral projective variety $V$ of general type, of arbitrary positive dimension, over a number field $k$, and the assertion is that $V(F)$ is not Zariski dense in $V$ for every number field $F$ containing $k$.

The archive also gives an explicit bound in Serre's question. If $E$ is a non-CM elliptic curve over a number field $K$ of degree $d$, then the image of $\rhobar_{E,p}$ contains $\SL_2(\F_p)$ for every prime
\[
  p>2^{2^{2^{20}}}d^{\,4},
\]
and $\rhobar_{E,p}$ is surjective if, moreover, $p$ is unramified in $K$. Over $\Q$, surjectivity is asserted for every prime $p>2^{2^{161}}$. These explicit bounds go beyond Theorem~\ref{thm:main}.

Our aim here is to show by a short geometric argument that uniformity follows from weak Bombieri--Lang alone. In particular, any proof of Conjecture~\ref{conj:BL} makes Theorem~\ref{thm:main} and its three corollaries unconditional.

\Needspace{10\baselineskip}
\subsection{Main results}\label{ss:results}

Our main result is as follows.

\begin{theorem}\label{thm:main}
Assume Conjecture~\ref{conj:BL}. For every integer $d\geq1$ there exists a constant $P(d)$ with the following property. If $K$ is a number field of degree at most $d$, $E$ is a non-CM elliptic curve over $K$ and $p>P(d)$ is a prime, then
\[
\rhobar_{E,p}(G_K)\supseteq\SL_2(\F_p).
\]
\end{theorem}

The Weil pairing explains why some condition on the determinant is necessary. The determinant of $\rhobar_{E,p}$ is the mod $p$ cyclotomic character $\chi_p\colon G_K\to\F_p^\times$, whose image is the subgroup of index $[K\cap\Q(\zeta_p):\Q]$ in $\F_p^\times$. If this index is greater than one, then $\rhobar_{E,p}$ cannot be surjective, whatever the elliptic curve $E$. For instance, if $p$ is an odd prime and $K$ is the quadratic subfield of $\Q(\zeta_p)$, then $\chi_p(G_K)$ is the group of squares in $\F_p^\times$, so $\rhobar_{E,p}$ is not surjective for any elliptic curve over $K$. As this happens for every odd prime $p$, full surjectivity can fail at arbitrarily large primes even in degree two. What Theorem~\ref{thm:main} says is that for $p>P(d)$ this is the only obstruction. More precisely,
\[
\rhobar_{E,p}(G_K)=\bigl\{g\in\GL_2(\F_p) : \det g\in\chi_p(G_K)\bigr\},
\]
a subgroup of index $[K\cap\Q(\zeta_p):\Q]\leq d$ in $\GL_2(\F_p)$. Derickx \cite{Der} pointed out this obstruction to the formulation with full surjectivity in \cite[Conjecture~1.4]{BELOV}. Bourdon \cite[Hypothesis~1 and Theorem~9]{Bourdon26} showed that the finiteness of the isolated $j$-invariants of any given degree follows as soon as the $p$-adic image contains $\SL_2(\Z_p)$ for every prime $p$ larger than a constant depending only on the degree of the field. Theorem~\ref{thm:main} gives this containment, by the lifting lemma used in \S\ref{sec:proofs}.

If $p$ is unramified in $K$, then $K\cap\Q(\zeta_p)=\Q$, since $p$ is totally ramified in $\Q(\zeta_p)$. For a fixed $K$ this excludes only the finitely many primes dividing its discriminant, and gives the following answer to Serre's question.

\begin{corollary}\label{cor:serre}
Assume Conjecture~\ref{conj:BL} and let $K$ be a number field of degree $d$. Then $\rhobar_{E,p}$ is surjective for every non-CM elliptic curve $E$ over $K$ and every prime $p>P(d)$ which is unramified in $K$. In particular, Question~\ref{q:serre} has a positive answer for $K$.
\end{corollary}

Thus, under Conjecture~\ref{conj:BL}, the uniformity hypothesis can be removed from each of the results recalled in \S\ref{ss:applications}. In particular, the Bombieri--Lang conjecture and Serre's modularity conjecture over $K$ together imply the conclusion of \cite[Theorem~5.3]{Tur} for Fermat's equation over each imaginary quadratic field $K$ of class number one.

In the Borel case, Theorem~\ref{thm:main} gives a conditional analogue of Mazur's theorem which is uniform in the degree of the number field.

\begin{corollary}\label{cor:isogenies}
Assume Conjecture~\ref{conj:BL}. Let $K$ be a number field of degree at most $d$ and let $E$ be a non-CM elliptic curve over $K$. If $E$ admits a $K$-rational isogeny of prime degree $p$, then $p\leq P(d)$.
\end{corollary}

In particular, for a fixed number field the primes at which a non-CM curve admits an isogeny of Momose's third type are bounded. Momose expected that for sufficiently large $p$, depending on the field, only CM curves could give isogenies of this type \cite[\S5, p.~345]{Mom}.

Finally, we deduce a uniform bound for the adelic representation. Let
\[
\rho_E\colon G_K\longrightarrow\GL_2(\Zhat)
\]
be the representation given by the action of $G_K$ on all the torsion points of $E$. If $E$ is non-CM, the image of $\rho_E$ is open, hence of finite index, in $\GL_2(\Zhat)$, by Serre's open image theorem \cite[\S4.4]{Ser}.

\begin{corollary}\label{cor:adelic}
Assume Conjecture~\ref{conj:BL}. For every integer $d\geq1$ there exists a constant $I(d)$ such that
\[
\bigl[\GL_2(\Zhat):\rho_E(G_K)\bigr]\leq I(d)
\]
for every number field $K$ of degree at most $d$ and every non-CM elliptic curve $E$ over $K$.
\end{corollary}

For $K=\Q$ it was observed by Zywina \cite[Remark~1.6(i)]{ZywIndices} that a positive answer to Question~\ref{q:serre} implies a bound of this kind. The proof of Corollary~\ref{cor:adelic} combines Theorem~\ref{thm:main} with a result of Bourdon, Ejder, Liu, Odumodu and Viray \cite{BELOV}, which controls the image of $\rho_E$ at a fixed finite set of primes, and with group-theoretic lemmas of Zywina \cite{Zyw}. 

Corollary~\ref{cor:adelic} also gives a bound for cyclic isogenies of arbitrary degree. Indeed, let $K$ and $E$ be as in the corollary. If $E$ admits a $K$-rational cyclic isogeny of degree $N>1$, its kernel is a cyclic subgroup of order $N$ in $E[N]$ preserved by $G_K$. The group $\GL_2(\Z/N\Z)$ acts transitively on the $N\prod_{\ell\mid N}(1+1/\ell)$ cyclic subgroups of order $N$, where the product runs over primes. The index of the adelic image is therefore at least this large, so $N<I(d)$.

\begin{remark}\label{rem:hyp}
(1) The proof of Theorem~\ref{thm:main} uses Conjecture~\ref{conj:BL} only for varieties defined over the cyclotomic field $\Q(\zeta_{29})$, but without any restriction on their dimension; see Remark~\ref{rem:lang}.

(2) Our proof here does not yield explicit values for $P(d)$ and $I(d)$, since the point bound of Abramovich and Voloch is ineffective.
\end{remark}

\subsection{Idea of the proof}\label{ss:idea}

Let $E$ be a non-CM elliptic curve over a number field $K$ of degree $d$, and let $p>29$ be a prime such that the image of $\rhobar_{E,p}$ does not contain $\SL_2(\F_p)$. A well-known group-theoretic argument (Lemma~\ref{lem:dickson}) shows that, after passing to an extension $F/K$ of degree at most $60$, we are in one of two situations. Either $E$ admits an isogeny of degree $p$ defined over $F$, or the image of $G_F$ is contained in a non-split Cartan subgroup. In the language of modular curves, $E$ gives rise to a point on $X_0(p)$ or on $X_{\mathrm{ns}}(p)$ which is defined over a field of degree at most $60d$. The difficulty in Serre's question is that these are points on infinitely many different curves, one for each prime $p$. A bound for the number of points of bounded degree on each of these curves, even a uniform one, would be of no help, since it would not prevent every one of them from having such a point.

The idea is to use the pair $(E,p)$ to produce many points on a single variety, which does not depend on $p$. The variety is the Siegel modular threefold $X=\Ag_2(29)$, which parametrises principally polarised abelian surfaces with a symplectic level $29$ structure, and the points come from abelian surfaces isogenous to $E\times E$.

\begin{enumerate}[label=(\alph*),leftmargin=2em]
\item Suppose that $E$ has an isogeny $E\to E'$ of degree $p$ defined over $F$, and consider the abelian surface $E\times E'$. Hayashida \cite[\S8]{Hay} showed that this surface has at least $h(-4p)/2$ inequivalent principal polarisations, where $h(-4p)$ is the class number of the quadratic order of discriminant $-4p$. All of them are defined over $F$, because all the endomorphisms of $E\times E'$ are.
\item Suppose that the image of $G_F$ is contained in a non-split Cartan subgroup. Then $E[p]$ is a one-dimensional vector space over a field $\FF$ with $p^2$ elements, all of whose elements commute with the action of $G_F$. Thus, although $E$ has no endomorphisms besides the integers, its $p$-torsion has plenty of them. For each of the $p+1$ elements $\alpha\in\FF$ of norm $-1$, the graph of $\alpha$ is a $G_F$-stable subgroup of $E[p]\times E[p]$ which is maximal isotropic for the Weil pairing, and by a construction of Frey and Kani \cite{FK} the quotient $B_\alpha$ of $E\times E$ by this graph is a principally polarised abelian surface over $F$. At most two of these $\alpha$ are scalars. For every other $\alpha$, the two factors of $E\times E$ can be recovered from the polarised surface $B_\alpha$. Their images are the only elliptic curves through the origin of smallest degree with respect to the polarisation. An isomorphism of polarised surfaces must therefore preserve or exchange these two curves, and it acts on each of them by a sign. This leaves at most four values of $\alpha$ in each isomorphism class, hence at least $(p-1)/4$ classes.
\end{enumerate}

In both cases the surfaces we consider are related to $E\times E$ by an isogeny of degree $p$ or $p^2$ defined over $F$. Since $p\ne29$, they all acquire a symplectic level $29$ structure over the same field $L=F(E[29])$, whose degree over $\Q$ is at most $60\,d\,\#\GL_2(\F_{29})$ (Lemma~\ref{lem:field}), and we obtain at least $h(-4p)/2$, respectively $(p-1)/4$, points in $X(L)$. On the other hand, a theorem of Brunebarbe \cite{Bru} asserts that every positive-dimensional geometric subvariety of $X$ is of general type, and under the Bombieri--Lang conjecture this implies, by the theorem of Abramovich and Voloch, that the number of points of $X$ over a number field is bounded in terms of the degree of the field alone (Lemma~\ref{lem:count}). Since both $h(-4p)$ and $(p-1)/4$ tend to infinity with $p$, we obtain a bound for $p$ in terms of $d$.

The field $L$ may change with $E$ and with $p$, but its degree is bounded independently of both, and this is why the same upper bound applies every time. The level $29$, on the other hand, stays fixed throughout. We chose $29$ because it is the first prime above $24$, the threshold in Brunebarbe's theorem for abelian surfaces.

\subsection{Related work}

Masser and W\"ustholz had already used isogenous abelian varieties to bound the image of $\rhobar_{E,p}$. In \cite[\S\S3--4]{MW} they consider the quotient of $E$ by a Galois-stable line of $E[p]$ and, when the image of $\rhobar_{E,p}$ is commutative, the quotient of $E\times E$ by the graph of a non-scalar element of this image, and they apply their isogeny estimates to these quotients. The reduction to extensions of degree at most $60$ which we use in Lemma~\ref{lem:dickson} is also taken from their paper. The use of the isogeny estimates is the reason why their bound depends on the height of $E$. In our argument the isogeny estimate is replaced by a count of points on $X$, and the points are obtained by varying the polarisation in the first case and the quotient in the second. In a very recent preprint, Hamada \cite{Ham} proposes a deduction of a positive answer to Question~\ref{q:serre} over $\Q$ from a form of the $abc$ conjecture. It seems that graphs in $E\times E$ appear in Hamada's work as well, in a height estimate.

Mazur's Durham lecture \cite{Maz} already connected Lang's conjecture with rational isogenies. According to Merel's account \cite[\S6, Question~C]{Mer}, Mazur deduced from Lang's conjecture a universal bound on the number of isomorphism classes in a $K$-isogeny class, with at most finitely many exceptional $j$-invariants for each fixed number field $K$. A single isogeny of large prime degree gives only two members of an isogeny class, so a bound on the number of members does not by itself control that prime. Ullmo \cite[Conjecture~4.1]{Ull} conjectured a bound on the degrees of cyclic isogenies of non-CM curves over a fixed field. We have seen in \S\ref{ss:results} that under Conjecture~\ref{conj:BL} such a bound holds, and that it depends only on the degree of the field. Bourdon \cite[Theorem~9]{Bourdon26} had shown that a bound of this kind follows if there are only finitely many isolated $j$-invariants in each degree. Cadoret \cite[\S1.5]{Cad} showed that Bombieri--Lang for certain surfaces implies that the pairs of $K$-rational $j$-invariants of $K$-isogenous elliptic curves are not Zariski dense in $Y(1)\times Y(1)$.

Abramovich and V\'arilly-Alvarado also used Siegel moduli spaces to study uniformity. For principally polarised abelian varieties of fixed dimension over a fixed number field, they used Lang's conjecture to bound the exponent of a full $p$-power level structure at any fixed $p$ \cite{AVALang}. Under Vojta's conjecture they bounded the full level itself \cite{AVAVojta}. In our proof the level is fixed in advance, and it is the number of polarised surfaces that grows.

\subsection{Organisation of the paper}

In Section~\ref{sec:siegel} we recall the results of Brunebarbe and of Abramovich and Voloch, we deduce the uniform bound for the number of points on the Siegel threefold $X$, and we explain how to produce points of $X$ which are defined over a common field. Section~\ref{sec:borel} deals with elliptic curves which admit a rational isogeny, and Section~\ref{sec:cartan} with those whose mod $p$ image is contained in a non-split Cartan subgroup. The main results are proved in Section~\ref{sec:proofs}.

\subsection*{Notation and conventions}

If $F$ is a field of characteristic zero, $\overline F$ denotes an algebraic closure of $F$ and $G_F=\Gal(\overline F/F)$. A \emph{polarisation} of an abelian variety $B$ over $F$ is a homomorphism $\lambda\colon B\to B^\vee$ defined over $F$ which, over $\overline F$, is the homomorphism attached to an ample line bundle; it is \emph{principal} if it is an isomorphism. An isomorphism between polarised abelian varieties $(B,\lambda)$ and $(B',\lambda')$ is an isomorphism $f\colon B\to B'$ such that $f^\vee\circ\lambda'\circ f=\lambda$. If $f\colon B\to B'$ is a homomorphism and $\lambda'$ is a polarisation of $B'$, we write $f^*\lambda'=f^\vee\circ\lambda'\circ f$. For an elliptic curve $E$ we denote by $\lambda_E$ its canonical principal polarisation, and by $e_p\colon E[p]\times E[p]\to\mu_p$ the Weil pairing.

\subsection*{AI Declaration}

AI tools played an essential role in this work. The author used Claude (lately model Fable~5.2) from Anthropic and ChatGPT (lately model 6 Pro) from OpenAI in long conversations about this problem as early as 2025, when the first reasoning models became available to general public. The plan of the proof, which is to count points on a fixed Siegel modular threefold over a common field of bounded degree, and the idea of using the count of principal polarisations on $E\times E'$ in Section~\ref{sec:borel} arose in conversations of the author with these models. The use of Frey and Kani's gluing in Section~\ref{sec:cartan}, the argument distinguishing the resulting surfaces, and the deduction of Corollary~\ref{cor:adelic} from Theorem~\ref{thm:main} were found using the tools in sessions directed by the author, who then checked them. A first version of the argument was written by the author with assistance from ChatGPT. All parts of the final manuscript were written by the author, who repeatedly used the tools to polish them. The author has checked all the arguments and takes full responsibility for the content of the paper.

\section{Points of bounded degree on a Siegel modular threefold}\label{sec:siegel}

Fix a primitive $29$th root of unity $\zeta_{29}\in\overline{\Q}$ and put $k_0=\Q(\zeta_{29})$.

\subsection{The moduli space}\label{ss:moduli}

Let $L$ be a field containing $k_0$ and let $(B,\lambda)$ be a principally polarised abelian surface over $L$. The polarisation induces the Weil pairing
\[
e_\lambda\colon B[29]\times B[29]\longrightarrow\mu_{29},
\]
which is alternating, non-degenerate and compatible with the action of $G_L$. A \emph{symplectic level $29$ structure} on $(B,\lambda)$ is a basis $(P_1,P_2,Q_1,Q_2)$ of the $\Z/29\Z$-module $B[29]$ which consists of points defined over $L$ and satisfies
\[
e_\lambda(P_i,Q_j)=\zeta_{29}^{\delta_{ij}},\qquad e_\lambda(P_i,P_j)=e_\lambda(Q_i,Q_j)=1\qquad(1\leq i,j\leq2).
\]
Since the level is at least $3$, the principally polarised abelian surfaces endowed with a symplectic level $29$ structure have a fine moduli space $X=\Ag_2(29)$, which is a smooth, geometrically irreducible, quasi-projective variety of dimension $3$ over $k_0$; see for instance \cite[\S10.3.1]{Fon}. In particular, for every field $L\supseteq k_0$, the set $X(L)$ is in bijection with the set of isomorphism classes of triples $(B,\lambda,\alpha)$ over $L$, where $\alpha$ is a symplectic level $29$ structure on $(B,\lambda)$. All we shall use is that two triples which define the same point of $X(L)$ have isomorphic underlying polarised surfaces.

\subsection{A uniform bound}

The following theorem of Brunebarbe is the geometric input of this paper.

\begin{theorem}[Brunebarbe {\cite[Theorem~1.4]{Bru}}]\label{thm:bru}
Let $g\geq1$ and $n>12g$ be integers. Then every positive-dimensional subvariety of the moduli space $\Ag_g(n)_{\C}$ of principally polarised complex abelian varieties of dimension $g$ with a symplectic level $n$ structure is of general type.
\end{theorem}

Since $29>24$, the theorem applies to $X$. Under Conjecture~\ref{conj:BL} it follows easily that $X$ has only finitely many points over any given number field. The next lemma, which is a special case of a theorem of Abramovich and Voloch, says that the number of points is moreover bounded in terms of the degree of the number field.

\begin{lemma}\label{lem:count}
Assume Conjecture~\ref{conj:BL}. For every integer $D\geq1$ there is a constant $U(D)$ such that
\[
\#X(L)\leq U(D)
\]
for every number field $L$ which contains $k_0$ and satisfies $[L:\Q]\leq D$. Moreover, $U$ can be chosen to be a non-decreasing function of $D$.
\end{lemma}

\begin{proof}
Fix an embedding of $\overline{\Q}$ into $\C$. If $Z$ is a positive-dimensional subvariety of $X_{\overline{\Q}}$, then $Z_{\C}$ is a subvariety of $X_{\C}$, hence it is of general type by Theorem~\ref{thm:bru}, and so is $Z$. In the terminology of Abramovich and Voloch \cite[Definition~1.4]{AV}, the variety $X$ is therefore geometrically mordellic. We now apply \cite[Theorem~1.7]{AV} to the family $X\to\Spec k_0$. It shows that for every integer $e\geq1$ there is a constant $N_e$ such that $\#X(L)\leq N_e$ for every extension $L/k_0$ of degree $e$.

This theorem is stated in \cite{AV} under two hypotheses. The first one is the fibred power conjecture of Caporaso, Harris and Mazur, which has since been proved by Abramovich \cite[Theorem~0.1]{Abr}. The second one is the weak Lang conjecture, that is, the analogue of Conjecture~\ref{conj:BL} for varieties of general type over finitely generated fields of characteristic zero. When the theorem is applied to a single geometrically mordellic variety, however, the proof only uses this conjecture over the base field, as Bresciani observes \cite[proof of Theorem~B]{Bres}, and here the base field is the number field $k_0$. For a variety of general type over $k_0$, the required non-density follows by applying Conjecture~\ref{conj:BL} to a smooth projective model and restricting to a common dense open subset.

Finally, since $[k_0:\Q]=28$, we can take $U(D)$ to be the largest of the constants $N_e$ with $e\leq D/28$ (and $U(D)=0$ if $D<28$).
\end{proof}

\begin{remark}\label{rem:lang}
Thus for Lemma~\ref{lem:count}, and hence for all the results of this paper, it suffices to assume Conjecture~\ref{conj:BL} for varieties over $k_0=\Q(\zeta_{29})$. On the other hand, the proof of \cite[Theorem~1.7]{AV} uses fibred powers of auxiliary families whose dimensions can exceed that of $X$. This is why we assume the conjecture in arbitrary dimension.
\end{remark}

\subsection{Many surfaces over one field}

We now explain how we are going to produce points of $X$. The following lemma will be applied twice, in Sections~\ref{sec:borel} and~\ref{sec:cartan}. For an integer $d\geq1$ we put
\[
U_d=U\bigl(60\,d\,\#\GL_2(\F_{29})\bigr),
\]
where $U$ is the function of Lemma~\ref{lem:count}.

\begin{lemma}\label{lem:field}
Let $K$ be a number field of degree at most $d$, let $E$ be an elliptic curve over $K$, let $F/K$ be an extension of degree at most $60$, and put $L=F(E[29])$.
\begin{enumerate}[label=\textup{(\roman*)}]
\item The field $L$ contains a primitive $29$th root of unity and $[L:\Q]\leq60\,d\,\#\GL_2(\F_{29})$.
\item Assume Conjecture~\ref{conj:BL}. Let $(B_1,\lambda_1),\dots,(B_r,\lambda_r)$ be principally polarised abelian surfaces over $F$ which are pairwise non-isomorphic over $\Kbar$. Suppose that for every $i$ there is an isogeny $E\times E\to B_i$ which is defined over $F$ and whose degree is prime to $29$. Then $r\leq U_d$.
\end{enumerate}
\end{lemma}

\begin{proof}
(i) The Weil pairing $E[29]\times E[29]\to\mu_{29}$ is surjective and compatible with the Galois action. As all the points of $E[29]$ are defined over $L$, so are the $29$th roots of unity. The group $\Gal(L/F)$ acts faithfully on $E[29]\cong(\Z/29\Z)^2$, hence $[L:F]\leq\#\GL_2(\F_{29})$ and
\[
[L:\Q]=[L:F]\,[F:K]\,[K:\Q]\leq60\,d\,\#\GL_2(\F_{29}).
\]

(ii) By (i) we may view $L$ as an extension of $k_0$. For each $i$, an isogeny $E\times E\to B_i$ as in the statement has degree prime to $29$, so it restricts to an isomorphism of $G_F$-modules between $(E\times E)[29]$ and $B_i[29]$. Therefore all the points of $B_i[29]$ are defined over $L$. The Weil pairing $e_{\lambda_i}$ is a non-degenerate alternating form on $B_i[29]$, which is a vector space of dimension $4$ over $\F_{29}$, so $B_i[29]$ has a basis $\alpha_i$ which is symplectic in the sense of \S\ref{ss:moduli}, and this basis consists of points defined over $L$. The triples $(B_i,\lambda_i,\alpha_i)$ give distinct points of $X(L)$, since their underlying polarised surfaces are pairwise non-isomorphic over $\Kbar$. We conclude that
\[
r\leq\#X(L)\leq U_d
\]
by Lemma~\ref{lem:count} and part (i).
\end{proof}

It is essential in (ii) that the $B_i$ acquire their level structures over one and the same field $L$. Lemma~\ref{lem:count} bounds $\#X(L)$ for each such field. The union as $L$ varies can already be infinite for $[L:\Q]\leq\#\GL_2(\F_{29})$. To see this, take the product polarisation on $E\times E$ for each elliptic curve $E/\Q$ and choose a symplectic level structure over $\Q(E[29])$. The two factors are the only elliptic subgroups of degree one, since the degree on such a subgroup is the sum of the degrees of its two projections, counting a constant map as degree zero. Thus distinct $j(E)$ give distinct points of $X$.

\section{Rational isogenies and principal polarisations}\label{sec:borel}

In this section we deal with elliptic curves which admit a rational isogeny of prime degree. For a negative integer $\Delta\equiv0,1\pmod4$ we denote by $h(\Delta)$ the class number of the imaginary quadratic order of discriminant $\Delta$, that is, the number of $\SL_2(\Z)$-equivalence classes of primitive positive definite binary quadratic forms of discriminant $\Delta$.

\begin{proposition}\label{prop:borel}
Assume Conjecture~\ref{conj:BL}. Let $K$ be a number field of degree at most $d$, let $E$ be a non-CM elliptic curve over $K$ and let $F/K$ be an extension of degree at most $60$. If $E$ admits an isogeny of prime degree $p\neq29$ which is defined over $F$, then
\[
h(-4p)\leq2\,U_d.
\]
\end{proposition}

\begin{proof}
Let $\phi\colon E\to E'$ be such an isogeny and put $A=E\times E'$. We proceed in three steps.

\emph{Step 1: the endomorphisms of $A$ are defined over $F$.} The elliptic curve $E'$ is isogenous to $E$, hence it is also non-CM, and $\Hom_{\Kbar}(E,E')$ is a free $\Z$-module of rank one. If $\psi$ is a generator of this module, then $\phi=n\psi$ for some integer $n$, and $p=\deg\phi=n^2\deg\psi$ forces $n=\pm1$, since $p$ is prime. Hence $\Hom_{\Kbar}(E,E')=\Z\phi$, so that $p$ is the smallest degree of an isogeny from $E$ to $E'$, and, dually, $\Hom_{\Kbar}(E',E)=\Z\phi^\vee$, where $\phi^\vee$ is the dual isogeny. It follows that
\[
\End_{\Kbar}(A)=\left\{\begin{pmatrix}a&b\,\phi^\vee\\ c\,\phi&e\end{pmatrix}:a,b,c,e\in\Z\right\},
\]
and in particular that every endomorphism of $A_{\Kbar}$ is defined over $F$.

\emph{Step 2: the principal polarisations of $A$ are defined over $F$.} Let $\lambda_0\colon A\to A^\vee$ be the product of the canonical principal polarisations of $E$ and $E'$, which is defined over $F$. If $\lambda$ is a principal polarisation of $A_{\Kbar}$, then $\lambda_0^{-1}\circ\lambda$ is an automorphism of $A_{\Kbar}$. By Step~1 it is defined over $F$, and hence so is $\lambda$. For the convenience of the reader we note that these polarisations can be written down explicitly. The principal polarisations of $A_{\Kbar}$ correspond to the automorphisms of $A_{\Kbar}$ which are symmetric and totally positive with respect to the Rosati involution of $\lambda_0$ \cite[Proposition~2.1]{Lan}, and a short computation shows that they are the homomorphisms
\[
\lambda_0\circ\begin{pmatrix}a&b\,\phi^\vee\\ b\,\phi&c\end{pmatrix}\qquad\text{with }a,b,c\in\Z,\ a>0\text{ and }ac-pb^2=1.
\]
The pull-back of such a polarisation to $E\times E$ along the isogeny $1\times\phi$ is given, with respect to the product polarisation of $E\times E$, by the positive definite matrix $\left(\begin{smallmatrix}a&pb\\ pb&pc\end{smallmatrix}\right)$, which has determinant $p$.

\emph{Step 3: counting.} By a theorem of Lange \cite[Theorem~5.1]{Lan}, which goes back to work of Hayashida \cite{Hay} (see also \cite[\S6]{RS}), the number of isomorphism classes of principal polarisations of $A_{\Kbar}$ is equal to the number of $\GL_2(\Z)$-equivalence classes of positive definite symmetric matrices in $M_2(\Z)$ of determinant $p$, where $\gamma\in\GL_2(\Z)$ acts by $M\mapsto\gamma^{t}M\gamma$. (The theorem is stated for complex abelian surfaces. It applies to $A_{\Kbar}$ after choosing an embedding of $\Kbar$ into $\C$, because all the endomorphisms of $A_{\C}$ are defined over $\Kbar$. It involves the smallest degree of an isogeny between the two elliptic curves, which is $p$ by Step~1, and matrices with coprime entries, a condition which is automatic here, since the square of a common divisor of the entries divides $p$.) Now a positive definite symmetric integral matrix $\left(\begin{smallmatrix}a&b\\ b&c\end{smallmatrix}\right)$ of determinant $p$ is the same thing as a positive definite binary quadratic form $aX^2+2bXY+cY^2$ of discriminant $-4p$; every form of discriminant $-4p$ is of this shape, and $\SL_2(\Z)$-equivalent matrices correspond to properly equivalent forms. Since $\SL_2(\Z)$ has index $2$ in $\GL_2(\Z)$, every $\GL_2(\Z)$-equivalence class is the union of at most two $\SL_2(\Z)$-equivalence classes. Taking into account only the primitive forms, we conclude that $A_{\Kbar}$ has at least $h(-4p)/2$ pairwise non-isomorphic principal polarisations.

By Step~2 the corresponding principally polarised abelian surfaces are defined over $F$. Moreover, $1\times\phi\colon E\times E\to A$ is an isogeny defined over $F$ of degree $p\neq29$. Lemma~\ref{lem:field}(ii) now gives $h(-4p)/2\leq U_d$.
\end{proof}

To deduce a bound for $p$ from Proposition~\ref{prop:borel} we need to know that the class numbers $h(-4p)$ tend to infinity.

\begin{lemma}\label{lem:classnumber}
We have $h(-4p)\to\infty$ as $p\to\infty$ through the primes.
\end{lemma}

\begin{proof}
If $p=2$ or $p\equiv1\pmod4$, then $-4p$ is a fundamental discriminant. If $p\equiv3\pmod4$, then $-4p$ is the discriminant of the order $\Z[\sqrt{-p}]$ of conductor $2$ in the field $\Q(\sqrt{-p})$, whose maximal order $\mathcal O$ has discriminant $-p$. In this case the natural map $\Pic(\Z[\sqrt{-p}])\to\Pic(\mathcal O)$ is surjective (see the paragraph after Lemma~4.8 in \cite{RS}), so $h(-4p)\geq h(-p)$. In both cases the claim follows from Heilbronn's theorem \cite{Hei} (see also \cite[p.~294]{HL}), which asserts that $h(\Delta)\to\infty$ as $\Delta\to-\infty$ through the fundamental discriminants.
\end{proof}

\section{Non-split Cartan subgroups and quotients of \texorpdfstring{$E\times E$}{E × E}}\label{sec:cartan}

Throughout this section $K$ is a number field, $E$ is a non-CM elliptic curve over $K$, $F/K$ is a finite extension and $p$ is an odd prime such that $\rhobar_{E,p}(G_F)$ is contained in a non-split Cartan subgroup of $\Aut(E[p])$. Recall that this means that there is a subring $\FF$ of $\End_{\F_p}(E[p])$ which is a field with $p^2$ elements and such that $\rhobar_{E,p}(G_F)\subseteq\FF^\times$. Then $E[p]$ is a vector space of dimension one over $\FF$, and every element of $\FF$ commutes with the action of $G_F$ on $E[p]$. For $\alpha\in\FF$ we write $\Nm(\alpha)=\alpha^{p+1}\in\F_p$ for its norm. It is equal to the determinant of $\alpha$, viewed as an $\F_p$-linear endomorphism of $E[p]$, and therefore
\begin{equation}\label{eq:weil}
e_p(\alpha P,\alpha Q)=e_p(P,Q)^{\Nm(\alpha)}\qquad\text{for all }P,Q\in E[p].
\end{equation}
We write $\lambda_0$ for the product polarisation of $E\times E$.

\subsection{The surfaces \texorpdfstring{$B_\alpha$}{Bα}}

For $\alpha\in\FF^\times$ we consider the graph of $\alpha$,
\[
\Gamma_\alpha=\{(P,\alpha P):P\in E[p]\}\subset E[p]\times E[p]=(E\times E)[p],
\]
and the quotient
\[
q_\alpha\colon E\times E\longrightarrow B_\alpha=(E\times E)/\Gamma_\alpha,
\]
which is an isogeny of degree $p^2$.

\begin{lemma}\label{lem:glue}
Let $\alpha\in\FF$ be an element of norm $-1$. Then the abelian surface $B_\alpha$ and the isogeny $q_\alpha$ are defined over $F$, and there is a unique principal polarisation $\lambda_\alpha$ of $B_\alpha$ such that
\begin{equation}\label{eq:pullback}
q_\alpha^*\lambda_\alpha=p\,\lambda_0.
\end{equation}
This polarisation is defined over $F$.
\end{lemma}

\begin{proof}
The subgroup $\Gamma_\alpha$ is stable under $G_F$, because $\alpha$ commutes with the action of $G_F$ on $E[p]$. Hence $B_\alpha$ and $q_\alpha$ are defined over $F$. By \eqref{eq:weil} we have $e_p(\alpha P,\alpha Q)=e_p(P,Q)^{-1}$ for all $P,Q\in E[p]$, in other words $\alpha$ is an anti-isometry of $E[p]$ with respect to the Weil pairing. Under this condition, the polarisation $p\lambda_0$ descends to a principal polarisation of the quotient of $E\times E$ by the graph of $\alpha$. This is the construction of Frey and Kani \cite[\S1]{FK}; see also \cite[Proposition~2.3]{FPR}. The reason is that $\Gamma_\alpha$ is a maximal isotropic subgroup of the kernel $(E\times E)[p]$ of $p\lambda_0$ for the Weil pairing attached to $p\lambda_0$, which is the product of the Weil pairings on the two factors.

The polarisation $\lambda_\alpha$ is unique because $q_\alpha$ is an isogeny, so that a homomorphism $\mu\colon B_\alpha\to B_\alpha^\vee$ is determined by $q_\alpha^\vee\circ\mu\circ q_\alpha$. Finally, if $\sigma\in G_F$, then the conjugate of $\lambda_\alpha$ by $\sigma$ also satisfies \eqref{eq:pullback}, since $q_\alpha$ and $\lambda_0$ are defined over $F$. By uniqueness it is equal to $\lambda_\alpha$, and therefore $\lambda_\alpha$ is defined over $F$.
\end{proof}

\subsection{Elliptic curves on \texorpdfstring{$B_\alpha$}{Bα}}

There are $p+1$ elements of norm $-1$ in $\FF$, and we have to decide when two of them give isomorphic polarised surfaces. The idea is to recover the two factors of $E\times E$ from the pair $(B_\alpha,\lambda_\alpha)$.

By an \emph{elliptic curve on} an abelian surface $B$ we mean an abelian subvariety of $B$ of dimension one. If $\lambda$ is a polarisation of $B$ and $C$ is an elliptic curve on $B$ with inclusion $\iota\colon C\to B$, then $\iota^*\lambda$ is a polarisation of $C$, hence it is equal to $n\lambda_C$ for a unique integer $n\geq1$. We call $n$ the \emph{degree} of $C$ with respect to $\lambda$. It is the degree of the restriction to $C$ of a line bundle which defines $\lambda$. Clearly, an isomorphism of polarised abelian surfaces maps elliptic curves to elliptic curves of the same degree.

For coprime integers $a$ and $b$ we consider the homomorphism
\[
u_{a,b}\colon E\longrightarrow E\times E,\qquad P\longmapsto(aP,bP),
\]
and we denote its image by $E_{a,b}$. Thus $E_{1,0}=E\times0$ and $E_{0,1}=0\times E$ are the two factors of $E\times E$.

\begin{lemma}\label{lem:curves}
Let $\alpha\in\FF\smallsetminus\F_p$ be an element of norm $-1$.
\begin{enumerate}[label=\textup{(\roman*)}]
\item The elliptic curves on $(B_\alpha)_{\Kbar}$ are the curves $q_\alpha(E_{a,b})$, where $a$ and $b$ are coprime integers, and the degree of $q_\alpha(E_{a,b})$ with respect to $\lambda_\alpha$ is $p(a^2+b^2)$. In particular, $(B_\alpha)_{\Kbar}$ contains exactly two elliptic curves of degree $p$, namely the images of the two factors of $E\times E$, and all the other elliptic curves on it have degree at least $2p$.
\item Let $\beta\in\FF\smallsetminus\F_p$ be another element of norm $-1$. Then the polarised abelian surfaces $(B_\alpha,\lambda_\alpha)$ and $(B_\beta,\lambda_\beta)$ are isomorphic over $\Kbar$ if and only if
\[
\beta\in\{\alpha,\,-\alpha,\,\alpha^{-1},\,-\alpha^{-1}\}.
\]
\end{enumerate}
\end{lemma}

\begin{proof}
We work over $\Kbar$ throughout the proof.

(i) We first determine the elliptic curves on $E\times E$. Let $C$ be such a curve. At least one of the two projections $C\to E$ is non-zero, so $C$ is isogenous to $E$ and there is a non-zero homomorphism $E\to E\times E$ with image $C$. As $\End(E)=\Z$, this homomorphism is of the form $P\mapsto(aP,bP)$ for some integers $a$ and $b$, not both zero, and dividing $a$ and $b$ by their greatest common divisor does not change its image. Hence $C=E_{a,b}$ for some coprime integers $a$ and $b$. Note that $u_{a,b}$ is a closed immersion: if $r$ and $s$ are integers such that $ra+sb=1$, then $(P_1,P_2)\mapsto rP_1+sP_2$ is a left inverse of $u_{a,b}$.

Next we claim that $E_{a,b}\cap\Gamma_\alpha=0$. Let $P\in E$ be a point such that $(aP,bP)\in\Gamma_\alpha$. Then $aP$ and $bP$ are killed by $p$, hence so is $P=r(aP)+s(bP)$, and the relation $bP=\alpha(aP)$ reads $(b-a\alpha)P=0$, where $b-a\alpha$ is regarded as an element of $\FF$. This element is not zero. Indeed, if $p$ divides $a$ then $p$ does not divide $b$, and if $p$ does not divide $a$ then $b-a\alpha=0$ would give $\alpha=b/a\in\F_p$, contrary to our assumption. As $\FF$ is a field, we get $P=0$, which proves the claim. Consequently $q_\alpha\circ u_{a,b}\colon E\to B_\alpha$ is a closed immersion, and $q_\alpha(E_{a,b})$ is an elliptic curve on $B_\alpha$. Conversely, if $C$ is an elliptic curve on $B_\alpha$, then the connected component of the identity of $q_\alpha^{-1}(C)$ is an elliptic curve on $E\times E$ which maps onto $C$, so $C=q_\alpha(E_{a,b})$ for some coprime integers $a$ and $b$. Moreover, $E_{a,b}$ is the connected component of the identity of $q_\alpha^{-1}(q_\alpha(E_{a,b}))=E_{a,b}+\Gamma_\alpha$, so it is determined by its image in $B_\alpha$.

We now compute the degrees. We have $u_{a,b}^*\lambda_0=(a^2+b^2)\lambda_E$, because the pull-back of $\lambda_E$ under multiplication by $n$ is $n^2\lambda_E$. By \eqref{eq:pullback} we get
\[
(q_\alpha\circ u_{a,b})^*\lambda_\alpha=u_{a,b}^*(p\lambda_0)=p(a^2+b^2)\lambda_E .
\]
Since $q_\alpha\circ u_{a,b}$ is an isomorphism from $E$ onto $q_\alpha(E_{a,b})$, this means that the degree of $q_\alpha(E_{a,b})$ with respect to $\lambda_\alpha$ is $p(a^2+b^2)$. Finally, the only pairs of coprime integers with $a^2+b^2=1$ are $(\pm1,0)$ and $(0,\pm1)$, which correspond to the two factors of $E\times E$, and for all the other pairs we have $a^2+b^2\geq2$.

(ii) Let $\iota_1,\iota_2\colon E\to E\times E$ be the inclusions of the two factors, and let $f$ be an isomorphism of polarised abelian surfaces from $(B_\alpha,\lambda_\alpha)$ to $(B_\beta,\lambda_\beta)$. By (i), applied to $\alpha$ and to $\beta$, $f$ maps the two elliptic curves of degree $p$ on $B_\alpha$ onto the two elliptic curves of degree $p$ on $B_\beta$. Hence there is a permutation $\tau$ of $\{1,2\}$ such that $f$ maps $q_\alpha(\iota_i(E))$ onto $q_\beta(\iota_{\tau(i)}(E))$ for $i=1,2$. Since $q_\alpha\circ\iota_i$ and $q_\beta\circ\iota_{\tau(i)}$ are isomorphisms from $E$ onto these curves and since the only automorphisms of $E$ are $\pm1$, we obtain
\[
f\circ q_\alpha\circ\iota_i=\varepsilon_i\,q_\beta\circ\iota_{\tau(i)}\qquad(i=1,2)
\]
for some signs $\varepsilon_1,\varepsilon_2\in\{\pm1\}$. As a homomorphism from $E\times E$ is determined by its restrictions to the two factors, this means that
\[
f\circ q_\alpha=q_\beta\circ s,
\]
where $s$ is the automorphism of $E\times E$ which permutes the two factors according to $\tau$ and multiplies them by $\varepsilon_1$ and $\varepsilon_2$. Comparing the kernels we get $s(\Gamma_\alpha)=\Gamma_\beta$. If $\tau$ is the identity, then $s(P,\alpha P)=(\varepsilon_1P,\varepsilon_2\alpha P)$ and $s(\Gamma_\alpha)=\Gamma_{\varepsilon_1\varepsilon_2\alpha}$. If $\tau$ is the transposition, then $s(P,\alpha P)=(\varepsilon_2\alpha P,\varepsilon_1P)$ and $s(\Gamma_\alpha)=\Gamma_{\varepsilon_1\varepsilon_2\alpha^{-1}}$. In both cases $\beta\in\{\pm\alpha,\pm\alpha^{-1}\}$.

Conversely, if $\beta$ is one of these four elements, then the computation above shows that there is an automorphism $s$ of $E\times E$, which permutes the two factors up to sign, such that $s(\Gamma_\alpha)=\Gamma_\beta$. It induces an isomorphism $f\colon B_\alpha\to B_\beta$ with $f\circ q_\alpha=q_\beta\circ s$. Since $s^*\lambda_0=\lambda_0$, we have
\[
q_\alpha^*(f^*\lambda_\beta)=s^*(q_\beta^*\lambda_\beta)=p\,s^*\lambda_0=p\,\lambda_0,
\]
and the uniqueness statement of Lemma~\ref{lem:glue} gives $f^*\lambda_\beta=\lambda_\alpha$.
\end{proof}

\begin{proposition}\label{prop:cartan}
Assume Conjecture~\ref{conj:BL}. Let $K$ be a number field of degree at most $d$, let $E$ be a non-CM elliptic curve over $K$, let $F/K$ be an extension of degree at most $60$ and let $p\neq29$ be an odd prime. If $\rhobar_{E,p}(G_F)$ is contained in a non-split Cartan subgroup, then
\[
p\leq4\,U_d+1.
\]
\end{proposition}

\begin{proof}
The norm map $\FF^\times\to\F_p^\times$ is surjective and its kernel has order $p+1$, so $\FF$ has exactly $p+1$ elements of norm $-1$. At most two of them belong to $\F_p$, because the norm of an element $c\in\F_p$ is $c^2$. The remaining elements, of which there are at least $p-1$, are partitioned into the sets $\{\alpha,-\alpha,\alpha^{-1},-\alpha^{-1}\}$, each of which has at most four elements, and by Lemma~\ref{lem:curves}(ii) elements which belong to different sets give polarised surfaces which are not isomorphic over $\Kbar$. We thus obtain at least $(p-1)/4$ principally polarised abelian surfaces $(B_\alpha,\lambda_\alpha)$ which are pairwise non-isomorphic over $\Kbar$. By Lemma~\ref{lem:glue} they are defined over $F$, and each of them is the target of the isogeny $q_\alpha\colon E\times E\to B_\alpha$, which is defined over $F$ and has degree $p^2$, prime to $29$. Lemma~\ref{lem:field}(ii) gives $(p-1)/4\leq U_d$.
\end{proof}

\section{Proofs of the main results}\label{sec:proofs}

\subsection{Proof of Theorem~\ref{thm:main}}

We begin with the group-theoretic reduction mentioned in the introduction. It is a consequence of the classification of the subgroups of $\GL_2(\F_p)$, and it is used in the same way in \cite{MW}.

\begin{lemma}\label{lem:dickson}
Let $p\geq5$ be a prime and let $G$ be a subgroup of $\GL_2(\F_p)$ which does not contain $\SL_2(\F_p)$. Then $G$ has a subgroup of index at most $60$ which is contained in a Borel subgroup or in a non-split Cartan subgroup of $\GL_2(\F_p)$.
\end{lemma}

\begin{proof}
If $p$ divides the order of $G$, then $G$ is contained in a Borel subgroup by \cite[Proposition~15]{Ser}. Suppose that the order of $G$ is prime to $p$ and let $H$ be the image of $G$ in $\PGL_2(\F_p)$. By \cite[Proposition~16]{Ser}, the group $H$ is cyclic, or dihedral, or isomorphic to $A_4$, $S_4$ or $A_5$. In the last three cases $H$ has order at most $60$, so the subgroup of $G$ consisting of the scalar matrices has index at most $60$ in $G$, and it is contained in every Borel subgroup. If $H$ is dihedral, we replace $G$ by the inverse image of a cyclic subgroup of index $2$ of $H$. We may therefore assume that $H$ is cyclic. If $H$ is trivial, then $G$ consists of scalar matrices and we are done. Otherwise, let $g\in G$ be an element whose image generates $H$. Then $g$ is not a scalar matrix and it is semisimple, because its order is prime to $p$. Hence the $\F_p$-algebra $\F_p[g]\subset M_2(\F_p)$ is isomorphic to $\F_p\times\F_p$ or to $\F_{p^2}$, and its group of units is a split or a non-split Cartan subgroup, which contains $G$ because every element of $G$ is the product of a power of $g$ and of a scalar matrix. It remains to note that a split Cartan subgroup is contained in a Borel subgroup.
\end{proof}

\begin{proof}[Proof of Theorem~\ref{thm:main}]
Let $K$ be a number field of degree at most $d$, let $E$ be a non-CM elliptic curve over $K$ and let $p>29$ be a prime. Suppose that the image of $\rhobar_{E,p}$ does not contain $\SL_2(\F_p)$. By Lemma~\ref{lem:dickson} there is an extension $F/K$ of degree at most $60$ such that $\rhobar_{E,p}(G_F)$ is contained in a Borel subgroup or in a non-split Cartan subgroup. In the first case there is a line in $E[p]$ which is stable under $G_F$, and the quotient map by this line is an isogeny of degree $p$ defined over $F$. Proposition~\ref{prop:borel} then gives $h(-4p)\leq2U_d$. In the second case Proposition~\ref{prop:cartan} gives $p\leq4U_d+1$. By Lemma~\ref{lem:classnumber} we may choose $P(d)\geq\max\{29,4U_d+1\}$ so large that $h(-4p)>2U_d$ for every prime $p>P(d)$. This excludes both cases when $p>P(d)$.
\end{proof}

\subsection{Proof of Corollaries~\ref{cor:serre} and \ref{cor:isogenies}}

Let $K$ be a number field of degree at most $d$, let $E$ be a non-CM elliptic curve over $K$ and let $p>P(d)$ be a prime. The image of $\rhobar_{E,p}$ contains $\SL_2(\F_p)$ by Theorem~\ref{thm:main}, hence it is the inverse image of its determinant, which is $\chi_p(G_K)$ by the properties of the Weil pairing. The group $\chi_p(G_K)$ is identified with $\Gal(\Q(\zeta_p)/K\cap\Q(\zeta_p))$, and if $p$ is unramified in $K$ then $K\cap\Q(\zeta_p)=\Q$, since $p$ is totally ramified in every subfield of $\Q(\zeta_p)$ other than $\Q$. In this case $\chi_p$ is surjective, and so is $\rhobar_{E,p}$. This proves Corollary~\ref{cor:serre}. As for Corollary~\ref{cor:isogenies}, if $E$ admits a $K$-rational isogeny of degree $p$, then the image of $\rhobar_{E,p}$ is contained in a Borel subgroup. Such a subgroup does not contain $\SL_2(\F_p)$, and therefore $p\leq P(d)$.

\subsection{Proof of Corollary~\ref{cor:adelic}}

Let $K$ be a number field of degree at most $d$, let $E$ be a non-CM elliptic curve over $K$ and put $G=\rho_E(G_K)$. We shall use the following notation. If $S$ is a set of primes, we put $\Z_S=\prod_{\ell\in S}\Z_\ell$, and we denote by $G_S$ the image of $G$ under the projection $\GL_2(\Zhat)\to\GL_2(\Z_S)$; if $S=\{\ell\}$ we simply write $G_\ell$. If $H$ is a closed subgroup of $\GL_2(\Zhat)$ or of $\GL_2(\Z_S)$, we denote by $H'$ the closure of its commutator subgroup. Note that $G'$ is contained in $G\cap\SL_2(\Zhat)$, and that the image of $G'$ in $\GL_2(\Z_S)$ is $(G_S)'$.

Let $S$ be the set of primes $\ell\leq\max\{5,P(d)\}$. It is a finite set which only depends on $d$.

\emph{Step 1: the primes outside $S$.} Let $\ell\notin S$. By Theorem~\ref{thm:main} the image of $G$ in $\GL_2(\F_\ell)$ contains $\SL_2(\F_\ell)$, and this implies that $G_\ell\supseteq\SL_2(\Z_\ell)$ \cite[Lemma~3.6]{Zyw}. Now $G$ is an open subgroup of $\GL_2(\Zhat)$ by Serre's open image theorem, hence $G'$ is an open subgroup of $\SL_2(\Zhat)$ \cite[Lemma~3.3]{Zyw}. Let $N$ be its level, that is, the smallest positive integer such that $G'$ contains the kernel of the reduction map $\SL_2(\Zhat)\to\SL_2(\Z/N\Z)$. By \cite[Lemma~3.5]{Zyw}, which applies because $\ell>5$, the prime $\ell$ does not divide $N$. As $\ell$ was an arbitrary prime outside $S$, we conclude that
\begin{equation}\label{eq:large}
G'\supseteq\{1\}\times\prod_{\ell\notin S}\SL_2(\Z_\ell),
\end{equation}
where $1$ denotes the identity element of $\SL_2(\Z_S)$.

\emph{Step 2: the primes in $S$.} By \cite[Proposition~6.1(1)]{BELOV}, applied to the set $S$ and to the set of all non-CM elliptic curves over number fields of degree at most $d$, there is a positive integer $M$, which is divisible only by primes in $S$ and which depends only on $d$, such that $G_S$ is the inverse image of its reduction modulo $M$. In particular $G_S$ contains the kernel $\Gamma_S(M)$ of the reduction map $\GL_2(\Z_S)\to\GL_2(\Z/M\Z)$, and therefore $(G_S)'\supseteq\Gamma_S(M)'$. The group $\Gamma_S(M)'$ is open in $\SL_2(\Z_S)$; this follows again from \cite[Lemma~3.3]{Zyw}, applied to the open subgroup $\Gamma_S(M)\times\prod_{\ell\notin S}\GL_2(\Z_\ell)$ of $\GL_2(\Zhat)$. Let $c(d)$ denote the index of $\Gamma_S(M)'$ in $\SL_2(\Z_S)$, which only depends on $d$.

\emph{Step 3: conclusion.} Since the image of $G'$ in $\SL_2(\Z_S)$ is $(G_S)'$, it follows from \eqref{eq:large} and from Step~2 that
\[
G'\supseteq\Gamma_S(M)'\times\prod_{\ell\notin S}\SL_2(\Z_\ell),
\]
and the group on the right has index $c(d)$ in $\SL_2(\Zhat)$. As $G'\subseteq G\cap\SL_2(\Zhat)$, we get $[\SL_2(\Zhat):G\cap\SL_2(\Zhat)]\leq c(d)$. On the other hand, the determinant of $\rho_E$ is the cyclotomic character, whose image has index $[K\cap\Q(\mu_\infty):\Q]\leq d$ in $\Zhat^\times$, where $\Q(\mu_\infty)$ denotes the field generated by all the roots of unity. Therefore
\[
\bigl[\GL_2(\Zhat):G\bigr]=\bigl[\Zhat^\times:\det G\bigr]\cdot\bigl[\SL_2(\Zhat):G\cap\SL_2(\Zhat)\bigr]\leq d\,c(d),
\]
and Corollary~\ref{cor:adelic} holds with $I(d)=d\,c(d)$. \qed

\begin{remark}
Even with an explicit value of $P(d)$, such as the one recalled in \S\ref{ss:announcement}, this argument would still require an effective bound for the integer $M$ in \cite[Proposition~6.1]{BELOV} in order to give a value for $I(d)$.
\end{remark}

\addtocontents{toc}{\protect\setcounter{tocdepth}{0}}

\bibliographystyle{amsplain}
\bibliography{refs}
\end{document}